\documentclass[11pt,a4paper]{article}
\usepackage[T1]{fontenc}
\usepackage{lmodern,mathpazo}
\usepackage{amsmath,amssymb,amsthm}
\usepackage[left=29mm,right=29mm,top=25mm,bottom=25mm]{geometry}
\usepackage{microtype}
\usepackage[hidelinks]{hyperref}
\hypersetup{pdftitle={A proof of Kendall's Markov group conjecture},
  pdflang={en},
  pdfauthor={Daniel Kmita and Carlos Lizama},
  pdfsubject={Continuous-time Markov chains and semigroups on countable state spaces},
  pdfkeywords={Markov group conjecture, continuous-time Markov chains, exit rates, total variation, Markov semigroups}}
\numberwithin{equation}{section}
\newtheorem{theorem}{Theorem}[section]
\newtheorem{lemma}[theorem]{Lemma}
\newtheorem{corollary}[theorem]{Corollary}

\newcommand{\R}{\mathbb{R}}
\newcommand{\Pp}{\mathbb{P}}
\newcommand{\E}{\mathbb{E}}
\newcommand{\1}{\mathbf{1}}
\newcommand{\norm}[1]{\lVert#1\rVert}
\newcommand{\tv}{d_{\mathrm{TV}}}
\newcommand{\law}{\mathcal L}
\newcommand{\HH}{\mathcal H}
\DeclareMathOperator{\Var}{Var}
\newcommand{\doi}[1]{\url{https://doi.org/#1}}
\begin{document}
\begin{center}
{\LARGE\bfseries A proof of Kendall's Markov group conjecture\par}
\vspace{7pt}
{\large Daniel Kmita\textsuperscript{1} and Carlos Lizama\textsuperscript{2}\par}
\vspace{5pt}
{\small
\textsuperscript{1}Departamento de Matem\'atica, Universidade Federal de Santa Catarina, Florian\'opolis, Brazil\\
\href{mailto:danieljkm77@gmail.com}{danieljkm77@gmail.com}\\[2pt]
\textsuperscript{2}Departamento de Matem\'atica y Ciencia de la Computaci\'on, Universidad de Santiago de Chile, Santiago, Chile\\
Corresponding author: \href{mailto:carlos.lizama@usach.cl}{carlos.lizama@usach.cl}\par}
\end{center}

\begin{abstract}
Kendall asked whether a continuous-time Markov chain on a countable state space can have arbitrarily large exit rates when its transition operator is invertible at one positive time. We prove that if the transition operator is bounded below on signed measures at a single positive time, then all exit rates are uniformly bounded. Thus, if the generator is unbounded, then for each positive observation time there are pairs of disjointly supported initial laws whose observed laws are arbitrarily close in total variation. The proof compares a chain started at a given state with one started at the destination of its first jump. They visit the same subsequent states, but the second chain omits the first holding time. We estimate how much later holding times can conceal this delay. Applying that estimate to overlapping groups of successive holding times yields a bound uniform in the starting state. For the generator \(A\) and the transition operator \(T(t)\), Poisson uniformization then gives \(t\norm{A}\le \tfrac12\norm{T(t)^{-1}}^2\) for every \(t>0\).
\end{abstract}

{\small\noindent\textbf{Acknowledgments.} Daniel Kmita  was financed in part by the Coordenação de Aperfeiçoamento
de Pessoal de Nível Superior - Brasil (CAPES) - Finance Code 001. Carlos Lizama acknowledges support from the Agencia Nacional de Investigaci\'on y Desarrollo (ANID), Chile, through Fondo Nacional de Desarrollo Cient\'ifico y Tecnol\'ogico (FONDECYT) grant 1260057.\par}

\section{Introduction}

For a continuous-time Markov chain on a finite state space, the transition operator at time \(t\) is the matrix exponential \(e^{tA}\). Its inverse recovers the initial law from the law at time \(t\). On a countably infinite state space, the chain can leave some states arbitrarily quickly. Kendall \cite[pp.~165--167]{Kendall} asked whether a Markov semigroup on such a space can extend to a strongly continuous group when its generator is unbounded. He showed that extension to a group is equivalent to invertibility of the transition operator on the whole space at one positive time. The Markov property is required only at forward times.

We prove that even stable recovery on the range of one transition operator forces a uniform bound on all exit rates. To state the result, let \(S\) be a nonempty finite or countably infinite set. We identify signed measures on \(S\) with real \(\ell^1(S)\) and write \(e_j\) for unit mass at \(j\). An operator is Markov if it is positive and preserves total mass on positive measures. With the column convention, \(p_{ij}(t)=(T(t)e_j)_i\) is the probability of going from \(j\) to \(i\). Every Markov operator is contractive, since \(|Tx|\le T|x|\). For a bounded operator \(B\) write
\[
 m(B)=\inf_{\norm{x}_1=1}\norm{Bx}_1 .
\]
Thus \(m(B)>0\) means that \(B\) is injective with bounded inverse on its range. For a bijective operator, \(m(B)=\norm{B^{-1}}^{-1}\). The exit rate at a state \(j\) is the parameter \(q_j\) of its exponential holding time, with \(q_j=0\) at an absorbing state. Section~\ref{sec:path} proves that the assumed lower bound gives this jump representation.

\begin{theorem}\label{thm:main}
Let \((T(t))_{t\ge0}\) be a strongly continuous Markov semigroup on \(\ell^1(S)\) with generator \(A\). If \(m(T(t_0))>0\) for some \(t_0>0\), then the exit rates are uniformly bounded and \(A\) is bounded on \(\ell^1(S)\). In particular, \(T(t)=e^{tA}\) has bounded inverse \(e^{-tA}\) for every \(t>0\).
\end{theorem}

In Kendall's terminology this proves that property \((G)\), extension to a group, implies property \((U)\), uniform continuity. The converse follows by exponentiating a bounded generator. Once boundedness is established, Corollary~\ref{cor:quant} shows how the norm of the inverse at any positive time controls the supremum of the exit rates. The theorem applies also on complex \(\ell^1\). A lower bound on complex vectors restricts to real vectors, and the operator norm of a real matrix on either space is the supremum of the absolute column sums.

\subsection{Earlier results and the remaining question}
Two approaches have shaped the problem. The first tests the probability of observing the initial state again. With \(g(t)=\inf_j p_{jj}(t)\), Kendall's identity \(\norm{T(t)-I}=2(1-g(t))\) shows why the diagonal is informative. Speakman \cite{Speakman}, Williams \cite{Williams} and Cuthbert \cite{Cuthbert} obtained restrictions on \(g\) for semigroups that fail to be uniformly continuous. Cuthbert also studied compactness assumptions on the transition operators \cite{Cuthbert72}. Mountford \cite{Mountford} proved that \(g(u)>1/2\) at some \(u>0\) suffices for uniform continuity. Under the group hypothesis, Williams \cite[p.~284]{Williams} observed that each state has finite exit rate. Kendall's question asks for a bound valid for all states simultaneously.

The second approach tests whether increasingly large finite chains can form a counterexample. For a direct sum of finite-state semigroups with generators \(A_n\), this would require bounded inverse norms \(\sup_n\norm{e^{-A_n}}<\infty\) together with \(\sup_n\norm{A_n}=\infty\). Kingman isolated this dimension-independent estimate \cite[\S2]{Kingman83}, revisited the full conjecture \cite[\S9]{Kingman06}, and discussed passage from bounded approximants to a general generator in Sections~3--4 of his Newton Institute preprint \emph{Spectra of positive matrices and the Markov group conjecture} (\href{https://api.newton.ac.uk/website/v0/events/preprints/NI06031}{NI06031}, 2006). Gl\"uck \cite[Theorem~1.3]{Gluck} proved a uniform estimate for generators already known to be bounded, by a method valid on arbitrary Banach lattices. This rules out the proposed direct sums. Applying the estimate to a general countable chain would require an approximation that also controls the inverse norms. Arora, Farkas, Gl\"uck and Rhandi \cite[p.~6]{AFGR} describe the decoupled theorem as a special case of the classical conjecture. Here the transition operator at the observation time is used twice on the given chain. Its lower bound first yields a nonexplosive jump representation. Applied to the difference between a point mass and its first-jump law, the same bound forces uniform control of the exit rates.

\subsection{Recovery of the initial law}
For probability laws \(\mu,\rho\), let \(\tv(\mu,\rho)=\sup_B |\mu(B)-\rho(B)|=\tfrac12\norm{\mu-\rho}_1\). Fan and Roch \cite[Appendix~A]{FanRoch} relate Kendall's question to the distinction between two possible initial states. With uniformly bounded rates they obtain a lower bound on signed measures and deduce uniform separation of the observations from distinct states. Our theorem gives the following converse in terms of initial \emph{laws}.

\begin{corollary}\label{cor:loss}
If the generator is unbounded, then for every \(t>0\) and every \(\varepsilon>0\) there exist probability laws \(\mu,\rho\) with disjoint supports such that \(\tv(T(t)\mu,T(t)\rho)<\varepsilon\).
\end{corollary}
The \hyperref[prf:loss]{proof at the end of Section~\ref*{sec:windows}} uses the positive and negative parts of a signed measure.

A chain with at most one jump per path illustrates the role of the initial laws. Consider disjoint triples \((u_n,v_n,w_n)\), \(n\ge1\). From \(u_n\) the chain jumps at rate \(n\) to either of the absorbing states \(v_n,w_n\) with equal probability. Put \(\rho_n=(e_{v_n}+e_{w_n})/2\). Then
\[
 T(t)e_{u_n}=e^{-nt}e_{u_n}+(1-e^{-nt})\rho_n,\qquad T(t)\rho_n=\rho_n .
\]
These formulas define a strongly continuous Markov semigroup by contractivity and density of the finitely supported vectors. Each three-state block is triangular with diagonal \(e^{-nt},1,1\), so \(T(t)\) is injective. For fixed \(t>0\), the observed law from \(u_n\) is at distance \((1+e^{-nt})/2\) from either absorbing point mass in its triple. All other pairs of distinct states give distance one. Individual states thus remain uniformly distinguishable. The disjoint initial laws \(e_{u_n}\) and \(\rho_n\) give observed laws at distance \(e^{-nt}\to0\). Recovery of an arbitrary initial law is therefore unique on the range and unstable.

\subsection{Proof outline}
Fix the observation time \(t_0\) and write \(M=1/m(T(t_0))\). At a state \(j\) with positive exit rate \(q_j\), let \(\nu_j\) be the distribution of the destination of the first jump. Since \(\nu_j(j)=0\), the lower bound for \(T(t_0)\) gives
\[
                  \tv(T(t_0)e_j,T(t_0)\nu_j)\ge M^{-1}.
\]
To compare these distributions, start one chain at \(j\) and the other at its first destination. Give them the same subsequent states and holding times. The second chain then omits exactly the first holding time. Lemmas~\ref{lem:paths} and~\ref{lem:pathclocks} justify this construction. Conditional on the entire sequence of visited states, the holding times before absorption are independent exponentials. Conditioning on the states leaves the clocks random, even when the number of jumps used in the comparison is chosen from that sequence.

Write \(a_n\) for the mean holding time at the \(n\)-th visited state. If the first delay has mean \(a_0\), a sum of subsequent holding times with standard deviation \((a_1^2+\cdots+a_m^2)^{1/2}\) smooths its effect. By Lemma~\ref{lem:smoothing}, adding the first delay changes the law of this sum by at most
\[
                     \frac{a_0}{(a_1^2+\cdots+a_m^2)^{1/2}} .
\]
Lemma~\ref{lem:prob} uses the first index \(m\) for which the accumulated means reach a fixed length \(L\). The cost of ignoring observations before entry into the last state of this window is then small. The lower bound \(M^{-1}\) forces a positive probability, uniform in the starting state, that the sum of the squared means in the window is at most a fixed multiple of \(a_0^2\).

The same probability bound holds conditional on the states visited up to any later jump. Every window starting at a nonabsorbing index within the initial window reaches at least its last index. Lemma~\ref{lem:overlap} uses this overlap to telescope the sums of squares. With uniformly positive probability, states with means at most a fixed multiple of \(a_0\) supply the full length \(L\). The telescoping bound on their expected contribution forces \(a_0\) to be bounded away from zero. The bound is uniform in \(j\), so the generator is bounded. This completes the proof of Theorem~\ref{thm:main}. Section~\ref{sec:related} treats loss of mass and gives a criterion for semigroups initially given without a continuity assumption. Section~\ref{sec:quant} derives the numerical estimate from the variance of a Poisson variable.

\section{A nonexplosive jump representation}\label{sec:path}
Fix \(t_0>0\) as in Theorem~\ref{thm:main} and put \(M=1/m(T(t_0))\). Contractivity gives \(M\ge1\), and
\begin{equation}\label{eq:lower}
       \norm{T(t_0)x}_1\ge M^{-1}\norm{x}_1
       \qquad (x\in\ell^1(S)).
\end{equation}
The entries \(p_{ij}(t)=(T(t)e_j)_i\) are transition probabilities from \(j\) to \(i\). They satisfy the Chapman--Kolmogorov equations by the semigroup law. For each \(j\in S\), Kolmogorov's extension theorem therefore gives a process \(X\) with initial state \(j\) and these transitions. Write \(\Pp_j\) for its law and \(\mathcal F_s=\sigma(X_u:0\le u\le s)\) for its natural filtration. Under the group hypothesis, Williams \cite[p.~284]{Williams} observed that the rate matrix is conservative and that its unique transition function is the minimal one. Here we derive the jump representation directly from \eqref{eq:lower}, before surjectivity of \(T(t_0)\) is known.

\begin{lemma}\label{lem:paths}
For every initial state \(j\), the process admits a c\`adl\`ag modification in the discrete topology on \(S\), with finitely many jumps on every compact time interval.
\end{lemma}
\begin{proof}
Fix a positive integer \(k\) and set \(b=kt_0\). For \(0\le s\le b\), the Markov property identifies the conditional law of the terminal state as the probability vector
\[
       Z_s=T(b-s)e_{X_s},\qquad
       Z_s(i)=\Pp_j(X_b=i\mid\mathcal F_s)\quad(i\in S).
\]
Each coordinate is a bounded martingale. Put \(D_b=\mathbb Q\cap[0,b)\). Doob's upcrossing inequality on the countable ordered set \(D_b\) gives, almost surely, one-sided limits of \(Z_s(i)\) along \(D_b\) at every point where the corresponding side is present. Indeed, failure of a one-sided limit of a bounded real function forces infinitely many crossings between some two rational levels. We can take the same event for all \(i\), since \(S\) is countable.

To pass from these coordinate limits to limits in \(\ell^1(S)\), take increasing finite sets \(F_r\) that exhaust \(S\). The mass of \(Z_s\) outside \(F_r\) is the nonnegative martingale \(\Pp_j(X_b\notin F_r\mid\mathcal F_s)\). Applying Doob's maximal inequality on finite subsets of \(D_b\) with terminal time \(b\) adjoined, and then exhausting \(D_b\), gives
\[
 \Pp_j\!\left(\sup_{s\in D_b}\sum_{i\notin F_r}Z_s(i)>\eta\right)
      \le \frac{\Pp_j(X_b\notin F_r)}{\eta}
      \qquad(\eta>0).
\]
The suprema decrease in \(r\), and the right side tends to zero. Applying the inequality at the positive rational values of \(\eta\) shows that the tails converge uniformly to zero on \(D_b\) almost surely. On this event, coordinate convergence on each finite \(F_r\) and uniform control outside \(F_r\) make \(Z_s\) Cauchy in \(\ell^1(S)\) on each side of each time. If \(z\) denotes such a limit at \(u\), then
\[
 \norm{T(s)Z_s-T(u)z}_1
    \le \norm{Z_s-z}_1+\norm{T(s)z-T(u)z}_1\longrightarrow0 .
\]
Here \(s\) tends to \(u\) on the chosen side in \(D_b\). This step uses strong continuity only on the fixed vector \(z\).

The semigroup law gives \(T(s)Z_s=T(b)e_{X_s}\). Distinct states \(i,l\in S\) have
\[
   \norm{T(b)e_i-T(b)e_l}_1
      =\norm{T(t_0)^k(e_i-e_l)}_1\ge 2M^{-k}
\]
by \eqref{eq:lower}. A convergent family of these columns must therefore be constant sufficiently close to its limit from the specified side. The state \(X_s\) on \(D_b\) is consequently constant on a sufficiently small one-sided neighbourhood on either side of each interior time, and on a right neighbourhood of zero.

Intersect the events just constructed over all positive integers \(k\). For each \(u\ge0\), choose \(b=kt_0>u\) and define \(\widetilde X_u\) by the right limit along rational times. All horizons give the same value because they use the same original rational observations near \(u\). One-sided constancy on the rational times makes \(\widetilde X\) right continuous and locally constant on a left neighbourhood of every \(u>0\). Infinitely many jumps on a compact interval would have an accumulation point, contradicting one of these one-sided constancies. On the exceptional null set choose the constant path at \(j\).

For each fixed \(u\ge0\), the right limit agrees with the original coordinate almost surely. Indeed,
\[
   \Pp_j(X_{u+h}\ne X_u)
      =\sum_{i\in S}p_{ij}(u)\bigl(1-p_{ii}(h)\bigr)
      \longrightarrow0\qquad(h\downarrow0)
\]
by strong continuity on each \(e_i\) and dominated convergence. Along any deterministic sequence of rational times decreasing to \(u\), the observations thus converge in probability to \(X_u\) and almost surely to \(\widetilde X_u\). Uniqueness of the limit in probability proves the assertion.
\end{proof}

We henceforth take the laws of these modifications on the space of c\`adl\`ag paths, use \(X\) for its coordinate process and take its natural filtration. The finite-dimensional distributions have been preserved, so the deterministic-time Markov property still holds. The endpoint of the window in Section~\ref{sec:delay} depends on future states. We therefore need the conditional law of the clocks given the entire sequence of states. For the usual jump-chain construction see also \cite[\S\S2.6--2.8]{Norris}.

\begin{lemma}\label{lem:pathclocks}
Let \(J_0=j,J_1,J_2,\ldots\) denote the successive states of \(X\), and \(H_0,H_1,H_2,\ldots\) their holding times. At a state from which there is no exit, repeat that state and assign infinite duration at every subsequent index. There are rates \(q_i\in[0,\infty)\) and transition laws \(\nu_i\) such that \(J\) is a Markov chain with transitions \(\nu_i\). At any state \(i\) with \(q_i>0\), we have \(\nu_i(i)=0\). Conditional on the entire sequence \(J\), the holding times are independent, with respective laws exponential of rate \(q_{J_n}\) when \(q_{J_n}>0\) and point mass at infinity when \(q_{J_n}=0\).
\end{lemma}
\begin{proof}
We first establish the Markov property at the times when a jump occurs. Let \(\sigma\) be a stopping time. On \(\{\sigma<\infty\}\), set \(\sigma_h=2^{-h}\lceil 2^h\sigma\rceil\) for integers \(h\ge1\), and set \(\sigma_h=\infty\) elsewhere. Fix \(0\le u_1<\cdots<u_r\), a bounded function \(f\) on \(S^r\), and put
\(
 g(i)=\E_i[f(X_{u_1},\ldots,X_{u_r})].
\)
For \(B\in\mathcal F_\sigma\) and finite \(R\), set \(C=B\cap\{\sigma\le R\}\). For each finite value \(v\) of \(\sigma_h\), the event \(C\cap\{\sigma_h=v\}\) belongs to \(\mathcal F_v\). Applying the deterministic-time Markov property on these events and summing yields
\[
  \E_j\bigl[\1_C f(X_{\sigma_h+u_1},\ldots,X_{\sigma_h+u_r})\bigr]
       =\E_j\bigl[\1_C g(X_{\sigma_h})\bigr],
\]
where the integrals are restricted to \(C\). As \(h\to\infty\), \(\sigma_h\downarrow\sigma\). Right continuity in the discrete state space makes each of the finitely many coordinates in this formula eventually constant on \(C\). Dominated convergence, followed by \(R\to\infty\), gives the same identity at \(\sigma\) on \(B\cap\{\sigma<\infty\}\). A monotone class argument extends it from cylinder functions to bounded measurable functions of the whole future path. In particular, the conditional law after a finite stopping time is the path law from \(X_\sigma\) given \(\mathcal F_\sigma\).

The successive jump times are stopping times in this filtration. The number of jumps up to \(t\) equals the supremum of
\(\sum_{d=1}^v\1_{\{X_{s_d}\ne X_{s_{d-1}}\}}\)
over partitions \(0=s_0<\cdots<s_v=t\) with rational interior points. Each change visible to a partition requires a jump. Conversely, local finiteness allows one to place a partition point between every two consecutive jumps. The endpoint \(t\) detects a possible jump there. This supremum is \(\mathcal F_t\)-measurable. The event that it is at least \(n\) is exactly the event that the \(n\)-th jump has occurred by \(t\).

Starting at \(i\), let \(\tau=\inf\{s>0:X_s\ne i\}\) and \(S_i(t)=\Pp_i(\tau>t)\). On \(\{\tau>t\}\), the current state is still \(i\). Applying the Markov property at \(t\) to the event of no exit in the next interval of length \(s\) gives \(S_i(t+s)=S_i(t)S_i(s)\). Right continuity at zero ensures \(\tau>0\) almost surely, hence \(S_i(t)\to1\) as \(t\downarrow0\). In particular, \(S_i(t)=S_i(t/n)^n>0\) for every \(t>0\) on choosing \(n\) large enough. The additive function \(-\log S_i\) is continuous at zero, so \(S_i(t)=e^{-q_i t}\) for a finite \(q_i\ge0\). If \(q_i=0\), the state is absorbing and we set \(\nu_i=\delta_i\). If \(q_i>0\), the first exit occurs at a finite time almost surely and its destination has distribution \(\nu_i(l)=\Pp_i(X_\tau=l)\), with \(\nu_i(i)=0\). On \(\{\tau>t\}\) the destination can be read from the path after \(t\). Therefore
\[
       \Pp_i(\tau>t,\ X_\tau=l)=S_i(t)\nu_i(l).
\]
The half-lines \((t,\infty)\) determine the holding-time law, so this identity gives independence of the first holding time and the destination.

Let \(\beta_i\) be the exponential law of rate \(q_i\) when \(q_i>0\), and \(\delta_\infty\) when \(q_i=0\). At each finite jump time, the stopping-time Markov property now gives the product kernel \(\beta_i(dh)\nu_i(l)\) for the next duration and destination, conditional on the past and the current state \(i\). The same kernel describes the deterministic repetition after absorption. By iteration, for \(1\le r\le m\), \(i_0=j\), and Borel subsets \(B_k\) of \([0,\infty]\), we have
\begin{align*}
 &\Pp_j\bigl(J_0=i_0,\ldots,J_m=i_m,\ H_k\in B_k\text{ for }0\le k<r\bigr)\\
 &\hspace{20mm}=
       \prod_{k=0}^{m-1}\nu_{i_k}(i_{k+1})
       \prod_{k=0}^{r-1}\beta_{i_k}(B_k).
\end{align*}
With all \(B_k=[0,\infty]\), the first product identifies the transition law of \(J\). For general \(B_k\), the identity integrates \(\prod_{k<r}\beta_{J_k}(B_k)\) correctly on every state cylinder, including cylinders whose last index \(m\) exceeds \(r\). These cylinders generate \(\sigma(J_0,J_1,\ldots)\). The monotone class theorem therefore gives
\[
   \Pp_j\bigl(H_k\in B_k\text{ for }0\le k<r\mid J\bigr)
           =\prod_{k=0}^{r-1}\beta_{J_k}(B_k)\qquad\text{almost surely}.
\]
This yields the claimed conditional product law.
\end{proof}

We can consequently sample \(J\) first and then sample independent unit-mean exponential variables \(E_0,E_1,\ldots\), independent of \(J\). Set \(a_n=1/q_{J_n}\) at a nonabsorbing index and \(a_n=\infty\) at an absorbing index. Taking \(H_n=a_nE_n\), with \(H_n=\infty\) in the latter case, recovers the joint law of the embedded chain and its holding times. The observation at any finite time is determined by these states and durations.

Finally, \(\sum_{n\ge0}a_n=\infty\) almost surely. Indeed, on any state sequence with a finite sum all indices are nonabsorbing, and the conditional expected total duration \(\E_j[\sum_n H_n\mid J]=\sum_n a_n\) is finite. The sum of the durations would then be finite almost surely on that event. Infinitely many genuine jumps would accumulate in finite time, contrary to Lemma~\ref{lem:paths}. This divergence ensures that every window of mean holding times used below reaches its prescribed length.

\section{Deleting the first holding time}\label{sec:delay}
Let \(j\) be a nonabsorbing state, and let \(\nu_j\) be the distribution of the state visited immediately after \(j\). Starting a chain with law \(\nu_j\) amounts to omitting the first holding time of a chain started at \(j\). We compare the two laws at time \(t_0\). The following estimate describes how subsequent holding times affect the comparison. We use the convention \(\tv(\mu,\rho)=\sup_B|\mu(B)-\rho(B)|\) for probability measures on either \(S\) or \(\R\).

\begin{lemma}\label{lem:smoothing}
Let \(Y=\sum_{k=1}^m c_k E_k\), where \(m\ge1\), \(c_k>0\), and the \(E_k\) are independent unit-mean exponential variables. If \(H\ge0\) is independent of \(Y\) and has finite mean, then
\[
     \tv(\law(Y+H),\law(Y))\le \frac{\E H}{(\sum_{k=1}^m c_k^2)^{1/2}} .
\]
\end{lemma}
\begin{proof}
Each \(c_kE_k\) has a log-concave density on \(\R\), namely \(c_k^{-1}e^{-x/c_k}\1_{[0,\infty)}(x)\). Its support is an interval and its logarithm is affine there. Convolution preserves log-concavity \cite[Proposition~3.5]{SW}, so \(Y\) has a log-concave density \(f\). The height bound \(\norm f_\infty^2\Var Y\le1\) is classical \cite[Proposition~2.1]{Bobkov}, see also \cite[\S2]{Devroye}. For these densities the bound follows from a comparison of quantiles. Write \(F\) for the distribution function, \(Q(u)=F^{-1}(u)\) for \(0<u<1\), and \(I(u)=f(Q(u))\). The density is positive and smooth on \((0,\infty)\): for successive convolutions with an exponential density this follows from the formula
\[
 (g*f_c)(x)=c^{-1}e^{-x/c}\int_0^x e^{y/c}g(y)\,dy,\qquad f_c(x)=c^{-1}e^{-x/c}\1_{[0,\infty)}(x).
\]
This formula also verifies preservation of log-concavity here. If \(g\) is log-concave, set \(k(y)=e^{y/c}g(y)\) on \((0,\infty)\) and extend it by zero to the left. For each \(z>0\), \(k(x-z)/k(x)\) is nondecreasing in \(x>0\), by concavity of \(\log k\) on its support. Integration in \(z\) shows that \(K(x)/k(x)\) is nondecreasing, where \(K(x)=\int_0^x k(y)\,dy\). Thus \((\log K)'=k/K\) is nonincreasing. Multiplying \(K\) by \(c^{-1}e^{-x/c}\) preserves log-concavity, and induction handles every finite sum.

The logarithm of \(f\) is concave, so \(I'(u)=(\log f)'(Q(u))\) is nonincreasing. Hence \(I\) is concave. Let \(h_*=\max f\), which is finite and attained: the density has a finite right limit at zero and, being integrable and log-concave, tends to zero at infinity. Choose a point of maximum \(x_*\) and put \(v=F(x_*)\), allowing \(v=0\). Since the endpoint limits of \(I\) are nonnegative, its chords from \(v\) give
\[
 I(u)\ge h_*u/v\quad(0<u<v),\qquad
 I(u)\ge h_*(1-u)/(1-v)\quad(v<u<1).
\]
For \(v=0\) only the second interval occurs, and \(I(0+) = h_*\).

Consider the increasing function
\[
 B(u)=\begin{cases}
   (v/h_*)\log(u/v),&0<u<v,\\
   -((1-v)/h_*)\log((1-u)/(1-v)),&v\le u<1 .
 \end{cases}
\]
For \(0<r<s<1\), integrating \(Q'=1/I\le B'\) on either side of \(v\) yields \(Q(s)-Q(r)\le B(s)-B(r)\). If \(U,V\) are independent uniform variables on \((0,1)\), the identity \(2\Var Q(U)=\E(Q(U)-Q(V))^2\) now bounds \(\Var Y\) by \(\Var B(U)\). For a unit exponential variable \(E\), the law of \(B(U)\) is the mixture \(v\,\law(-vE/h_*)+(1-v)\,\law((1-v)E/h_*)\). Indeed, rescaling a uniform variable on each nonempty branch of \(B\) gives a uniform variable on \((0,1)\), whose negative logarithm has law \(\law(E)\). At \(v=0\) only the second branch contributes. Using \(\E E=1\) and \(\E E^2=2\) gives
\[
 h_*^2\Var B(U)=2\{v^3+(1-v)^3\}-\{(1-v)^2-v^2\}^2
              =v^2+(1-v)^2\le1 .
\]
Independence of the original clocks gives \(\Var Y=\sum_{k=1}^{m}c_k^2\), proving the desired bound on the height of \(f\).
For \(u>0\), the superlevel set \(I_u=\{x:f(x)>u\}\) is an interval or is empty. Given \(h\ge0\), translating an interval by \(h\) removes length at most \(h\) at one end and adds length at most \(h\) at the other. Writing the difference of densities in terms of their superlevel sets and applying Tonelli's theorem, we obtain
\[
 \tv(\law(Y+h),\law(Y))
 =\tfrac12\int_\R |f(x-h)-f(x)|\,dx
 =\tfrac12\int_0^{\norm f_\infty}|(I_u+h)\mathbin{\triangle} I_u|\,du
 \le h\norm f_\infty .
\]
Here \(|\cdot|\) denotes Lebesgue measure. By independence, the law of \(Y+H\) is the mixture of the laws of \(Y+h\) with mixing measure \(\law(H)\). Integrating the bound for a fixed \(h\) proves the assertion.
\end{proof}

Fix the constants
\begin{equation}\label{eq:constants}
      L=\frac{t_0}{8M},\qquad D=\sqrt{1+16M^2},\qquad p=\frac1{2M}.
\end{equation}
Here \(L\) limits the expected duration before entry into the last state of a window. The choice of \(D\) ensures that, when the sum of squared means exceeds the threshold below, the smoothing estimate costs at most \(1/\sqrt{D^2-1}=1/(4M)\). The proof combines this with the two early-observation costs, whose sum is at most \(2L/t_0=1/(4M)\).

At a nonabsorbing index \(n\), let \(m(n)\) be the first index at which the accumulated \emph{mean} holding times starting from \(n\) reach \(L\). Define
\[
 m(n)=\min\Big\{m\ge n:\sum_{k=n}^{m}a_k\ge L\Big\},
 \qquad G_n=\Big\{\sum_{k=n}^{m(n)}a_k^2\le D^2a_n^2\Big\}.
\]
Since all means before a nonabsorbing index are finite and \(\sum_k a_k=\infty\) almost surely, \(m(n)\) is finite almost surely. If its window contains an infinite mean, \(G_n\) is false. We also take \(G_n\) to be false at absorbing indices. Both \(m(n)\) and \(G_n\), where defined, are determined by the state sequence \(J=(J_k)_{k\ge0}\).

\begin{lemma}\label{lem:prob}
Let \(\HH_n=\sigma(J_0,\ldots,J_n)\). At every nonabsorbing index,
\begin{equation}\label{eq:prob}
          \Pp_j(G_n\mid\HH_n)\ge p \qquad\text{almost surely}.
\end{equation}
\end{lemma}
\begin{proof}
The event \(G_n\) is the same function of \((J_n,J_{n+1},\ldots)\) as \(G_0\) is of \((J_0,J_1,\ldots)\). The Markov property of the embedded chain therefore gives \(\Pp_j(G_n\mid\HH_n)=\Pp_{J_n}(G_0)\) on \(\{a_n<\infty\}\). It suffices to prove the claim at index zero for an arbitrary nonabsorbing starting state \(j\).

Since \(\nu_j(j)=0\), we have \(\norm{e_j-\nu_j}_1=2\). Applying \eqref{eq:lower} to their difference yields
\begin{equation}\label{eq:separate}
  \tv(T(t_0)e_j,T(t_0)\nu_j)
   =\tfrac12\norm{T(t_0)(e_j-\nu_j)}_1\ge M^{-1}.
\end{equation}
Construct both observations with the same embedded chain and clocks from Section~\ref{sec:path}. The first process visits \(J_0,J_1,\ldots\), with holding times \(a_0E_0,a_1E_1,\ldots\). The second starts at \(J_1\) at time zero and uses \(a_1E_1,a_2E_2,\ldots\). Its initial law is \(\nu_j\). Given \(J_1=i\), the state sequence from index one has the law of the embedded chain started at \(i\), with the prescribed conditional clock laws. Thus the two observations at \(t_0\) have precisely the marginal laws in \eqref{eq:separate}.

Condition on \(J\), so that \(m=m(0)\) and all the means are fixed. If \(m=0\), then \(G_0\) holds because \(D\ge1\) and \(a_0<\infty\). Suppose \(m\ge1\). In each process replace the label at every index strictly before \(m\) by \(J_m\), retaining all holding times. The times of arrival at index \(m\) in the two processes are respectively
\[
 U=\sum_{k=0}^{m-1}a_kE_k,\qquad V=\sum_{k=1}^{m-1}a_kE_k .
\]
The second sum is zero if \(m=1\). At \(t_0\) the replacement can change the first observation only when \(U>t_0\), and the second only when \(V>t_0\). Because \(m\) is the first index reaching \(L\), \(\E(U\mid J)=\sum_{k=0}^{m-1}a_k<L\), and \(0\le V\le U\). Markov's inequality bounds each of these two conditional probabilities by \(L/t_0\). The conditional total variation cost for each replacement is at most the corresponding probability of a change under this coupling.

When \(J_m\) is absorbing, both modified observations equal \(J_m\) at every time. When \(J_m\) is nonabsorbing, all means through index \(m\) are finite. Both modified processes display \(J_m\) until they leave index \(m\). Their respective departure times are
\[
       Y+a_0E_0,\qquad Y,\qquad Y=\sum_{k=1}^{m}a_kE_k .
\]
A common probability kernel sends each departure time \(u\) to the law of the corresponding modified observation. For \(u>t_0\), it assigns mass one to \(J_m\). For \(0\le u\le t_0\), it assigns the law at elapsed time \(t_0-u\) obtained from \(J_{m+1},J_{m+2},\ldots\) using the clocks from index \(m+1\) onward. Once \(J\) is fixed, those clocks are independent of either departure time. A probability kernel contracts total variation, since its value on a measurable set is a function taking values in \([0,1]\). Lemma~\ref{lem:smoothing}, with \(H=a_0E_0\), therefore bounds the conditional distance between the modified laws by
\[
          \frac{a_0}{(\sum_{k=1}^{m}a_k^2)^{1/2}} .
\]

On \(G_0^c\) we necessarily have \(m\ge1\). In the nonabsorbing case, subtracting \(a_0^2\) from the sum defining \(G_0\) gives \(\sum_{k=1}^m a_k^2>(D^2-1)a_0^2=16M^2a_0^2\). The distance between the two modified laws is thus at most \(1/(4M)\), a bound that also covers the absorbing case. Adding the two replacement costs bounds the conditional distance between the original observations by \(2L/t_0+1/(4M)=1/(2M)\) on \(G_0^c\). On \(G_0\) their distance is at most one. The two marginal laws in \eqref{eq:separate} are mixtures over the same law of \(J\). Taking the supremum over measurable sets after averaging gives
\[
 M^{-1}\le \tv(T(t_0)e_j,T(t_0)\nu_j)
       \le \Pp_j(G_0)+\frac{1}{2M}\Pp_j(G_0^c)
       \le \Pp_j(G_0)+\frac1{2M} .
\]
This proves \(\Pp_j(G_0)\ge1/(2M)=p\), as required.
\end{proof}

\section{Uniform control of the exit rates}\label{sec:windows}
Fix a nonabsorbing starting state \(j\), so that \(a_0=1/q_j\) is deterministic. To bound \(a_0\) from below we distribute the length \(L\) over the means in the initial window. Set \(s_0=0\), \(s_n=\sum_{k<n}a_k\), and \(N=m(0)\). For \(n\ge0\) let
\[
    w_n=\min(s_{n+1},L)-\min(s_n,L).
\]
If \(s_n<\infty\), this is the length of \([s_n,s_{n+1})\cap[0,L)\). The formula gives zero when \(s_n=\infty\). Since \(s_{N}<L\le s_{N+1}\), all weights after \(N\) vanish. The weights telescope to \(\sum_n w_n=L\), and \(0\le w_n\le a_n\). Each weight \(w_n\) is determined by \(J_0,\ldots,J_n\), since these states determine \(s_{n+1}\). The event \(G_n\) also depends on subsequent states, so we use its conditional probability given \(\HH_n\).

\begin{lemma}\label{lem:overlap}
For every \(\varepsilon>0\), almost surely
\begin{equation}\label{eq:overlap}
       \sum_{n\ge0}w_n\1_{\{a_n\le\varepsilon\}}\1_{G_n}\le 2D^2\varepsilon .
\end{equation}
\end{lemma}
\begin{proof}
Fix a state sequence with \(N<\infty\). List in increasing order the indices \(n_1,\ldots,n_r\) for which \(w_{n_i}>0\), \(a_{n_i}\le\varepsilon\) and \(G_{n_i}\) holds. The list is finite because \(n_r\le N\) whenever it is nonempty. An empty list contributes zero. For a selected index \(n_i\) and every \(l\) with \(n_i\le l<N\), we have
\[
            \sum_{k=n_i}^{l}a_k\le\sum_{k=0}^{l}a_k<L .
\]
Consequently \(m(n_i)\ge N\), and every selected index \(n_i,\ldots,n_r\) lies in the window starting at \(n_i\). Put \(b_i=a_{n_i}>0\), \(R_i=(\sum_{h=i}^r b_h^2)^{1/2}\), and \(R_{r+1}=0\). By the window inclusion and the definition of \(G_{n_i}\),
\[
         R_i^2\le\sum_{k=n_i}^{m(n_i)}a_k^2\le D^2 b_i^2 .
\]
Thus \(R_i\le Db_i\). Using \(b_i^2=R_i^2-R_{i+1}^2\) and \(0\le R_{i+1}\le R_i\), we obtain
\[
       b_i\le D\frac{b_i^2}{R_i}
          =D(R_i-R_{i+1})\frac{R_i+R_{i+1}}{R_i}
          \le2D(R_i-R_{i+1}) .
\]
The sum telescopes to \(\sum_i b_i\le2DR_1\le2D^2 b_1\le2D^2\varepsilon\). Since \(w_{n_i}\le b_i\) for each selected index, this proves \eqref{eq:overlap}.
\end{proof}

\begin{proof}[Proof of Theorem~\ref{thm:main}]
For \(\varepsilon>0\), the factor \(w_n\1_{\{a_n\le\varepsilon\}}\) is \(\HH_n\)-measurable and vanishes at absorbing indices. By conditioning first on \(\HH_n\), Lemma~\ref{lem:prob} gives
\begin{align*}
 \E_j[w_n\1_{\{a_n\le\varepsilon\}}\1_{G_n}]
   &=\E_j[w_n\1_{\{a_n\le\varepsilon\}}\Pp_j(G_n\mid\HH_n)]\\
   &\ge p\,\E_j[w_n\1_{\{a_n\le\varepsilon\}}].
\end{align*}
This step uses only the conditional probability of each individual event. Summing over \(n\), applying Tonelli's theorem to the nonnegative terms and using \eqref{eq:overlap} gives
\begin{equation}\label{eq:expected}
        p\,\E_j\sum_{n\ge0}w_n\1_{\{a_n\le\varepsilon\}}\le 2D^2\varepsilon .
\end{equation}
Now take \(\varepsilon=Da_0\). On \(G_0\), the inequality \(\sum_{k=0}^N a_k^2\le D^2a_0^2\) implies \(a_n\le Da_0\) for every \(0\le n\le N\). All positive weights occur among these indices. Hence \(\sum_n w_n\1_{\{a_n\le Da_0\}}\ge L\1_{G_0}\). Applying \eqref{eq:expected} and \(\Pp_j(G_0)\ge p\) gives
\[
         p^2 L\le pL\Pp_j(G_0)\le 2D^3 a_0 .
\]
We conclude that \(q_j=1/a_0\le 2D^3/(p^2L)\). The constants \(D,p,L\) in \eqref{eq:constants} depend only on the observation time \(t_0\) and the lower bound \(M^{-1}\). The same estimate thus holds for every nonabsorbing starting state. Absorbing states have rate zero, so \(Q=\sup_j q_j<\infty\).

For every \(h>0\), remaining at \(j\) without a jump until \(h\) has probability \(e^{-q_jh}\). Thus \(p_{jj}(h)\ge e^{-q_jh}\). The absolute column sum of \(T(h)-I\) at \(j\) equals \((1-p_{jj}(h))+\sum_{i\ne j}p_{ij}(h)=2(1-p_{jj}(h))\). The operator norm on \(\ell^1(S)\) is the supremum of the absolute column sums, so
\[
       \norm{T(h)-I}=2\sup_j(1-p_{jj}(h))
            \le 2(1-e^{-Qh})\longrightarrow0\qquad(h\downarrow0).
\]
To identify the domain of the generator, consider the averaging operator defined for \(h>0\) by \(B_hx=h^{-1}\int_0^h T(s)x\,ds\). Then \(\norm{B_h-I}\le\sup_{0\le s\le h}\norm{T(s)-I}\to0\), so \(B_h\) is invertible for sufficiently small \(h\) by the Neumann series. For \(r>0\), the semigroup law gives
\[
  \frac{T(r)-I}{r} B_hx
   =\frac1h\left(\frac1r\int_h^{h+r}T(s)x\,ds
                  -\frac1r\int_0^r T(s)x\,ds\right)
   \longrightarrow\frac{T(h)x-x}{h}
   \qquad(r\downarrow0)
\]
by strong continuity. Therefore \(B_hx\in D(A)\) and \(AB_hx=(T(h)-I)x/h\) for every \(x\in\ell^1(S)\). Taking \(h\) with \(B_h\) invertible gives \(D(A)=\ell^1(S)\) and \(A=h^{-1}(T(h)-I)B_h^{-1}\), which is bounded. The orbit \(T(t)x\) then solves \(u'=Au\) with \(u(0)=x\) for every \(x\). Differentiation of \(e^{-tA}T(t)x\) yields \(T(t)=e^{tA}\), with inverse \(e^{-tA}\).
\end{proof}

\phantomsection\label{prf:loss}
\begin{proof}[Proof of Corollary~\ref{cor:loss}]
Fix \(t>0\). Theorem~\ref{thm:main} gives \(m(T(t))=0\), so there are real signed measures \(x_n\) of norm one with \(\norm{T(t)x_n}_1\to0\). Decompose \(x_n=x_n^+-x_n^-\) into its positive and negative parts and write \(u_n=\norm{x_n^+}_1\), \(v_n=\norm{x_n^-}_1\). Then \(u_n+v_n=1\). Mass conservation gives \(|u_n-v_n|=|\sum_i(T(t)x_n)_i|\le\norm{T(t)x_n}_1\). Thus \(u_n,v_n\to1/2\). For all sufficiently large \(n\) the laws \(\mu_n=x_n^+/u_n\) and \(\rho_n=x_n^-/v_n\) are well defined and have disjoint supports. The identity \(u_n(\mu_n-\rho_n)=x_n+(v_n-u_n)\rho_n\) yields
\[
 2u_n\,\tv(T(t)\mu_n,T(t)\rho_n)
     \le \norm{T(t)x_n}_1+|u_n-v_n|\longrightarrow0 .
\]
Choose \(n\) large enough that the distance is less than \(\varepsilon\).
\end{proof}

\section{Two consequences for other semigroup hypotheses}\label{sec:related}

Kingman's formulation in Section~1 of his Newton Institute preprint allows mass to disappear. In this convention a transition operator is \emph{substochastic}: it is positive and is a contraction on \(\ell^1(S)\). Adding one absorbing state accounts for the missing mass. The same construction is used for the finite-matrix embedding problem by Baake and Swinsburg \cite{BaakeSw}. The estimate below shows that adding this state preserves a positive lower bound.

\begin{corollary}\label{cor:killed}
Let \((U(t))_{t\ge0}\) be a strongly continuous semigroup of substochastic operators on \(\ell^1(S)\). If \(m(U(t_0))>0\) for some \(t_0>0\), its generator is bounded.
\end{corollary}
\begin{proof}
Write \(\sigma(x)=\sum_{i\in S}x_i\), let \(f_t=\sigma-\sigma U(t)\), and define on \(\ell^1(S)\oplus_1\R\)
\[
    \widetilde T(t)(x,z)=\big(U(t)x,\ z+f_t(x)\big).
\]
The second coordinate is the mass in the added state. The functional \(f_t\) is positive and the total mass is \(\sigma(x)+z\). The identity \(f_{t+s}=f_s+f_tU(s)\) proves the semigroup law, and strong continuity follows from that of \(U\). Thus \(\widetilde T\) is a strongly continuous Markov semigroup. Set \(c=m(U(t_0))\in(0,1]\). Positivity gives
\[
  \norm{f_{t_0}}=\sup_j f_{t_0}(e_j)
      =\sup_j(1-\norm{U(t_0)e_j}_1)\le 1-c .
\]
For arbitrary \(x,z\), the triangle inequality yields
\begin{align*}
 \norm{x}_1+|z|
  &\le (2-c)\norm{x}_1 + |z+f_{t_0}(x)|\\
  &\le \frac{2-c}{c}\big(\norm{U(t_0)x}_1+|z+f_{t_0}(x)|\big).
\end{align*}
Consequently \(m(\widetilde T(t_0))\ge c/(2-c)>0\). By Theorem~\ref{thm:main}, \(\widetilde T\) has a bounded generator \(\widetilde A\). If \(Jx=(x,0)\) and \(P(x,z)=x\), then \(U(t)=P\widetilde T(t)J\). Differentiation in operator norm at zero shows that the generator of \(U\) is \(P\widetilde A J\).
\end{proof}

A second consequence concerns the continuity required at the outset. For positive semigroups on atomic Banach lattices, Gl\"uck obtained a strong continuity criterion in Theorem~3.1 of his preprint \emph{Automatic time continuity of positive matrix and operator semigroups} (\href{https://arxiv.org/abs/2502.13625}{arXiv:2502.13625}, 2025). Combining his theorem with Theorem~\ref{thm:main} gives the following criterion.

\begin{corollary}
Let \(T(0)=I\) and \(T(t+s)=T(t)T(s)\) be a family of Markov operators on \(\ell^1(S)\). Assume that \(\{T(s)x:0\le s\le1\}\) is relatively compact in norm for every \(x\), and that \(m(T(t_0))>0\) for some \(t_0>0\). Then \(T(t)=e^{tA}\) for a bounded operator \(A\), and \eqref{eq:main} holds.
\end{corollary}
\begin{proof}
For each \(x\ne0\), \(\norm{T(t_0)x}_1\ge m(T(t_0))\norm{x}_1>0\). Thus no nonzero vector is annihilated at all positive times. Positivity, relative compactness of the stated orbits and this last condition are the hypotheses of Gl\"uck's theorem on the atomic lattice \(\ell^1(S)\). It follows that \(T\) is strongly continuous. Theorem~\ref{thm:main} gives boundedness of \(A\), and Corollary~\ref{cor:quant} below gives \eqref{eq:main}.
\end{proof}

\section{A quantitative consequence}\label{sec:quant}

Theorem~\ref{thm:main} gives a uniformly bounded family of exit rates. We can therefore apply Jensen's uniformization formula \cite{Jensen} with a single rate \(Q\) for the entire chain. This gives an explicit bound of the kind considered by Kingman in the conservative setting.

\begin{corollary}\label{cor:quant}
Under the hypotheses of Theorem~\ref{thm:main}, for every \(t>0\),
\begin{equation}\label{eq:main}
           t\norm{A}\le \tfrac12\norm{T(t)^{-1}}^2,
   \qquad \sup_{j\in S}q_j\le \frac{\norm{T(t)^{-1}}^2}{4t}.
\end{equation}
\end{corollary}
\begin{proof}
Write \(Q=\sup_{j\in S}q_j<\infty\). For \(q_j>0\), conditioning on the first jump gives
\[
  T(h)e_j=e^{-q_jh}e_j+
              \int_0^h q_j e^{-q_js}T(h-s)\nu_j\,ds .
\]
Replacing \(T(h-s)\nu_j\) in the integral by \(\nu_j\) incurs an error of \(\ell^1\)-norm at most
\[
  (1-e^{-q_jh})\sup_{0\le u\le h}\norm{T(u)\nu_j-\nu_j}_1=o(h)
\]
by strong continuity. Subtracting \(e_j\), dividing by \(h\) and passing to the limit gives \(Ae_j=q_j(\nu_j-e_j)\). Its \(\ell^1\)-norm is \(2q_j\), since \(\nu_j\) is a probability measure with \(\nu_j(j)=0\). If \(q_j=0\), then \(T(h)e_j=e_j\) for every \(h\) and \(Ae_j=0\). The column norm formula gives \(\norm A=\sup_j\norm{Ae_j}_1=2Q\). If \(Q=0\), then \(A=0\), which proves both bounds.

Suppose \(Q>0\) and put \(K=I+A/Q\). At a nonabsorbing state, \(Ke_j=(1-q_j/Q)e_j+(q_j/Q)\nu_j\) is a convex combination of two probability laws. At an absorbing state, \(Ke_j=e_j\). Thus \(K\) is Markov. Fix \(t>0\), set \(\lambda=Qt\), and let \(p_n=e^{-\lambda}\lambda^n/n!\) for \(n\ge0\). The uniformization formula follows by expanding \(T(t)=e^{\lambda(K-I)}\). Multiplication by \(tA=\lambda(K-I)\) and the identity \(\lambda p_{n-1}=np_n\) for \(n\ge1\) yield
\[
  T(t)=\sum_{n=0}^\infty p_nK^n,\qquad
  tAT(t)=\sum_{n=0}^\infty(n-\lambda)p_n K^n .
\]
Both series converge absolutely in operator norm because \(\norm{K^n}\le1\) and \(\sum_{n\ge0}np_n=\lambda\).

Let \(Z\) have the Poisson distribution with mean \(\lambda\). The triangle inequality, contractivity of \(K^n\) and Cauchy--Schwarz give
\[
  t\norm{AT(t)}
  \le \sum_{n\ge0}|n-\lambda|p_n
  = \E|Z-\lambda|
  \le \bigl(\E(Z-\lambda)^2\bigr)^{1/2}
  = \sqrt{\lambda}.
\]
The last equality is the Poisson variance formula. Theorem~\ref{thm:main} gives a bounded inverse at time \(t\). Multiplying \(tAT(t)\) on the right by that inverse and using \(\norm A=2Q\) yields
\[
  2\lambda=t\norm A\le \sqrt{\lambda}\,\norm{T(t)^{-1}} .
\]
Since \(\lambda=Qt>0\), division by \(\sqrt{\lambda}\) and squaring give \(4\lambda\le\norm{T(t)^{-1}}^2\). Substituting \(t\norm A=2\lambda\) and \(Q=\lambda/t\) gives the two bounds in \eqref{eq:main}.
\end{proof}

\section*{Statements and Declarations}
\noindent\textbf{Funding.} Daniel Kmita received support from a CAPES scholarship (Brazil). Carlos Lizama received support from ANID through FONDECYT grant 1260057 (Chile).\par
\smallskip
\noindent\textbf{Competing interests.} The authors declare that they have no competing interests.\par
\smallskip
\noindent\textbf{Data availability.} No datasets were generated or analysed in this study.\par
\end{document}